\documentclass[reqno,11pt]{amsart}
\usepackage{amssymb}
\usepackage{amsmath}
\usepackage[mathscr]{euscript}
\usepackage{graphicx}
\usepackage{comment}
\usepackage{enumitem}

\usepackage{hyperref}
\RequirePackage[dvipsnames]{xcolor}
\definecolor{halfgray}{gray}{0.55} 
\definecolor{webgreen}{rgb}{0,0.5,0}
\definecolor{webbrown}{rgb}{.6,0,0} 
\hypersetup{
  colorlinks=true, linktocpage=true, pdfstartpage=1,
  pdfstartview=FitV,
  breaklinks=true, pdfpagemode=UseNone, pageanchor=true,
  pdfpagemode=UseOutlines,
  plainpages=false, bookmarksnumbered, bookmarksopen=true,
  bookmarksopenlevel=1,
  hypertexnames=true,
  pdfhighlight=/O,
  urlcolor=webbrown, linkcolor=RoyalBlue,
  citecolor=webgreen,   pdftitle={},
  pdfauthor={},
  pdfsubject={2000 Mathematical Subject Classification: Primary:},%
  pdfkeywords={},
  pdfcreator={pdfLaTeX},
  pdfproducer={LaTeX with hyperref}
}

\usepackage[
  textwidth=15cm,
  textheight=22.7cm,
  centering]{geometry}

\numberwithin{equation}{section}
\theoremstyle{plain}
\newtheorem{theorem}{Theorem}[section]
\newtheorem{lemma}[theorem]{Lemma}
\newtheorem{corollary}[theorem]{Corollary}
\newtheorem{proposition}[theorem]{Proposition}
\theoremstyle{definition}
\newtheorem{definition}[theorem]{Definition}

\newtheorem{remark}[theorem]{Remark}

\title[Shadowing and uniform noncriticality]{Shadowing, the Perron property and uniform noncriticality in nonautonomous linear dynamics}

\author[D. Dragi\v cevi\'c]{Davor Dragi\v cevi\'c}
\address{Faculty of Mathematics, University of Rijeka, Radmile Matej\v ci\' c 2, 51000 Rijeka, Croatia}
\email{ddragicevic@math.uniri.hr}
\begin{document}

\begin{abstract}
We study the dynamics generated by a uniformly bounded two-sided sequence of bounded linear operators on a Banach space, without assuming that the operators are invertible. We prove that the shadowing property, the Perron property and uniform noncriticality of the adjoint system are equivalent. Since uniform noncriticality is the nonautonomous counterpart of quasi-hyperbolicity, our result extends the duality between shadowing and uniform expansivity established in the recent work of Dragi\v cevi\' c and Pituk.  In particular, we obtain a characterization of two-sided shadowing for not necessarily invertible operators in terms of quasi-hyperbolicity of their adjoints. A key ingredient of our approach is the equivalence between the solvability of the inhomogeneous difference equation in the space of bounded sequences and its solvability in the space of sequences converging to zero in both time directions. Finally, under appropriate additional hypotheses, we characterize the notion of an exponential trichotomy in terms of uniform noncriticality of the adjoint system.
\end{abstract}

\maketitle

\section{Introduction}

The study of the dynamics generated by bounded linear operators on infinite-dimensional spaces is an active area of research at the interface of dynamical systems and functional analysis. One of the remarkable features of linear dynamics is that many phenomena traditionally associated with nonlinear dynamical systems, including topological transitivity, mixing and various forms of chaos, occur for quite natural linear operators (see the monographs~\cite{BM,GEP}). At the same time, linearity makes it possible to investigate fundamental dynamical properties by means of methods from spectral theory and functional analysis. Linear dynamics is therefore of interest not only as a testing ground for ideas originating in the theory of nonlinear dynamical systems, but also as a subject in its own right. 

Two fundamental dynamical properties associated studied from 1960's onwards are shadowing and expansivity. Roughly speaking, shadowing asserts that approximate trajectories can be uniformly approximated by exact trajectories, whereas expansivity concerns the separation of distinct trajectories under iteration. We emphasize that shadowing plays an important role in the study of structural stability and in the justification of numerical computations of trajectories; see the pioneering works~\cite{Anosov,Bowen} and, for further developments,~\cite{PalmerBook,Pilyugin,PTik}. Over the last decade, considerable attention has been devoted to the interplay between shadowing, expansivity and hyperbolicity in the setting of linear dynamics. We refer in particular to~\cite{BCDMP,BMessa,BCG,CGP,BPeris, ML, DP2} and the references therein. Among the important discoveries in this area is that hyperbolicity fails to be necessary for shadowing of invertible operators in infinite-dimensional spaces. Thus, the spectral characterization of shadowing requires a finer distinction between different parts of the spectrum than the usual characterization of hyperbolicity.

In recent joint work with M.~Pituk~\cite{DP},  we established a duality between shadowing and uniform expansivity for invertible operators on arbitrary complex Banach spaces (see~\cite{Pituk} for earlier work on Hilbert spaces). More precisely, if $T$ is an invertible bounded linear operator on a complex Banach space $X$, then $T$ has the shadowing property if and only if its adjoint $T^*$ is uniformly expansive on $X^*$, where $X^*$ denotes the dual space of $X$. Equivalently, shadowing holds if and only if the surjectivity spectrum of $T$ is disjoint from the unit circle in the complex plane. Analogous characterizations were obtained for the positive shadowing property of an arbitrary bounded linear operator $T$, with the uniform expansivity of $T^*$ replaced by its quasi-hyperbolicity. The principal objective of the present paper is to establish a nonautonomous version of this duality, allowing also for noninvertible dynamics and working with two-sided trajectories and pseudotrajectories.

More precisely, let $X$ be a complex Banach space (all our main results remain valid for real Banach
spaces; see Remark~\ref{complexification}) and let $(T_n)_{n\in\mathbb Z}$ be a sequence of bounded linear operators on $X$ such that $\sup_{n\in\mathbb Z}\|T_n\|<\infty$. We consider the difference equation
\begin{equation}\label{ldeintro}
 x_{n+1}=T_nx_n,\qquad n\in\mathbb Z,
\end{equation}
and the associated adjoint equation
\begin{equation}\label{adjintro}
 \phi_n=T_n^*\phi_{n+1},\qquad n\in\mathbb Z.
\end{equation}
No invertibility assumption is imposed on the operators $T_n$. In particular, the adjoint equation is naturally viewed as an evolution proceeding backwards in time, without requiring the existence of inverses of the adjoint operators. We consider shadowing of arbitrary two-sided pseudotrajectories of~\eqref{ldeintro}  by exact solutions.

Our approach is closely related to a classical problem in the qualitative theory of differential and difference equations: the relationship between the solvability of an inhomogeneous linear equation for every bounded forcing term and the asymptotic behaviour of solutions of the corresponding homogeneous equation. The origins of this line of investigation go back to the pioneering works of O.~Perron~\cite{Perron}, for continuous-time dynamics, and Ta Li~\cite{Li} for discrete-time dynamics. Originally formulated on a half-line, such solvability conditions have subsequently been considered also on the whole line and for operators acting on infinite-dimensional spaces. These works gave rise to a vast literature on admissibility and its relationship with exponential stability, dichotomies and trichotomies; see, in particular, the classical contributions~\cite{MS,MSBook,CS,Coppel,DK}, as well as~\cite{Henry,ChL,Sasu,SasuTr}. In the present setting, the \emph{Perron property} means that for every bounded sequence $(y_n)_{n\in\mathbb Z}$ in $X$ the inhomogeneous equation
\[
 x_n-T_{n-1}x_{n-1}=y_n,\qquad n\in\mathbb Z,
\]
admits at least one bounded solution. 
 The relationship between this solvability property and shadowing (also referred to, in related literature, as Hyers--Ulam stability) has been exploited in the study of nonautonomous linear and nonlinear dynamics; see~\cite{BD0,BD,D2} and references therein.

In order to formulate a suitable nonautonomous counterpart of the result in~\cite{DP}, we use the notion of uniform noncriticality for the adjoint equation~\eqref{adjintro}. Recall that a bounded linear operator $S$ is called quasi-hyperbolic if there exists $N\in\mathbb N$ such that
\[
 \|S^Nv\|\leq \frac12\max\{\|v\|,\|S^{2N}v\|\}
 \qquad\text{for all }v\in X.
\]
This terminology was introduced by Batty and Tomilov~\cite{BT} in their study of quasi-hyperbolic operators and semigroups. For invertible operators, quasi-hyperbolicity is precisely uniform expansivity, whose spectral characterization was established in the classical papers of Eisenberg and Hedlund~\cite{Eis,Hed}. More generally, quasi-hyperbolicity is equivalent to the absence of approximate eigenvalues on the unit circle~\cite{BT}. Writing $T(m,n)=T_{m-1}\cdots T_n$ for $m>n$, and $T(n,n)=I$, we say that the adjoint equation is uniformly noncritical if, for some $N\in\mathbb N$,
\[
 \|T(n,n-N)^*\phi\|
 \leq \frac12\max\{\|\phi\|,\|T(n,n-2N)^*\phi\|\}
\]
for every $n\in\mathbb Z$ and $\phi\in X^*$. The same time scale $N$ must work simultaneously at every time $n$. In the autonomous case $T_n=T$ for all $n\in\mathbb Z$, this condition reduces exactly to quasi-hyperbolicity of $T^*$. Thus, uniform noncriticality represents a nonautonomous version of quasi-hyperbolicity, and it continues to make sense when the dynamics is not invertible. The terminology reflects the close connection with the uniform noncriticality  conditions used in the theory of differential equations and evolution families; see~\cite{K,MS,Palmer,EPR,EPR2,D,D2026preprint}.

Our main results (Theorems~\ref{MT}, \ref{equiv} and~\ref{MT2}) can be summarized as follows. Under the sole standing assumption of uniform boundedness of the coefficients, the following properties are equivalent:
\begin{enumerate}[label=\textup{(\roman*)}]
\item \eqref{ldeintro} has the shadowing property;
\item \eqref{ldeintro} has the Perron property;
\item \eqref{adjintro} is uniformly noncritical.
\end{enumerate}
In particular, no finite-dimensionality or reflexivity assumption on the phase space, and no invertibility assumption on the coefficients are needed. For a constant sequence of operators our result recovers the shadowing--uniform expansivity duality from~\cite[Theorem~2.1]{DP} in the invertible case and yields the corresponding characterization of two-sided shadowing for arbitrary bounded linear operators (Corollary~\ref{corof}). By the spectral characterization of quasi-hyperbolicity and the standard relation $\sigma_s(T)=\sigma_a(T^*)$, it also follows that an arbitrary bounded linear operator $T$ has two-sided shadowing if and only if $\sigma_s(T)\cap\mathbb T=\emptyset$. This also shows that two-sided shadowing and positive shadowing coincide for not necessarily invertible operators (see Corollary~\ref{ss}).

We briefly describe the main strategy of our arguments. The Perron property is equivalent to surjectivity of $I-\mathbb A$, where $\mathbb A$ is the operator on $\ell_\infty(X)$ (the space of two-sided bounded sequences on $X$) defined by $(\mathbb A x)_n=T_{n-1}x_{n-1}$. A crucial step is to show that this surjectivity condition is equivalent to surjectivity of $I-\mathbb A'$ on $c_0(X)$, where $\mathbb A'$ denotes the restriction of $\mathbb A$ to the space of sequences converging to zero as $n\to\pm\infty$ (Proposition~\ref{1913}). This equivalence is obtained by localization and successive approximation. The passage to $c_0(X)$ allows us to exploit its canonical duality with $\ell_1(X^*)$. On the latter space, the adjoint of $\mathbb A'$ is identified with the operator $\mathbb B$ given by $(\mathbb B\Phi)_n=T_n^*\phi_{n+1}$. We then show that uniform noncriticality of the adjoint equation is equivalent to quasi-hyperbolicity of $\mathbb B$ (Proposition~\ref{prop}). This identification opens the way to applying the spectral characterization of quasi-hyperbolicity due to Batty and Tomilov~\cite{BT}. In particular, the duality between the surjectivity spectrum and the approximate point spectrum underlies the equivalence between the Perron property and uniform noncriticality. More explicitly, the spectral condition $\sigma_a(\mathbb B)\cap\mathbb T=\emptyset$, or equivalently $\sigma_s(\mathbb A')\cap\mathbb T=\emptyset$, characterizes both the Perron property and shadowing. A further localization argument allows us to deduce the Perron property from two-sided shadowing without assuming that arbitrary inhomogeneous equations already have full trajectories.

Finally, we establish a connection between uniform noncriticality and exponential trichotomies in the sense of Elaydi and H\'ajek~\cite{EH}. Exponential trichotomies provide an appropriate framework for shadowing of nonautonomous systems for which a global exponential dichotomy need not exist (see~\cite{BD,D2,SasuTr}). Our last main result (Theorem~\ref{MT3}) shows that, provided that the spaces of bounded forward and backward initial data at time $0$ are complemented and that a bounded backward solution with zero terminal value must be identically zero, the original equation admits an exponential trichotomy if and only if the adjoint equation is uniformly noncritical. This complements the classical admissibility approach to trichotomies and is related to the characterization of dichotomy properties in terms of uniform noncriticality in continuous time~\cite{Palmer,EPR2,D,D2026preprint}. An important distinction is that our noncriticality condition is imposed on the adjoint system rather than on the original system, and the resulting splitting is an exponential trichotomy, not necessarily an exponential dichotomy on the whole line.

The paper is organized as follows. In Section~2, we recall the necessary facts concerning the spectra of bounded linear operators and quasi-hyperbolicity. In Section~3, we introduce the Perron property and uniform noncriticality of the adjoint equation and establish their corresponding operator-theoretic characterizations. The main results, including the characterizations of shadowing and exponential trichotomies, are obtained in Section~4.

\section{Preliminaries}

Let $X=(X, \|\cdot \|)$ be an arbitrary complex Banach space. By $L(X)$ we denote the space of all bounded linear operators, equipped with the operator norm. In addition, $X^*$ will denote the dual space of $X$. We will use the symbol $\| \cdot \|$ to denote the norm on all three spaces  $X$, $L(X)$ and $X^*$. 

We recall that the approximate point spectrum and the surjectivity spectrum of $T$ are defined as
\[
\sigma_{a}(T)=\{\lambda \in \mathbb C: \ \text{$\lambda I-T$ is not bounded from below}\}
\]
and
\[
\sigma_s(T)=\{\lambda \in \mathbb C: \ \text{$\lambda I-T$ is not surjective}\},
\]
respectively.
We will need the following classical result.
\begin{theorem}\label{thm:t11}
{\rm \cite[Chap. II, Par. 9, Theorem 5]{Mul}}\,
Let $T\in L(X)$. Then
\[
\text{$T$ is surjective $\iff$ $T^*$ is bounded from below.}
\]
Consequently, $\sigma_s(T)=\sigma_a(T^*)$.
\end{theorem}

We recall the concept of quasi-hyperbolicity introduced by Batty and Tomilov~\cite{BT}.
\begin{definition}
We say that $T\in L(X)$ is \emph{quasi-hyperbolic} if there exists $N\in \mathbb N$ such that 
\[
\|T^N v\| \le \frac 1 2 \max \{\|T^{2N}v\|, \|v\|\}, 
\]
for every $v\in X$.
\end{definition}
\begin{remark}
For invertible operators, the concept of quasi-hyperbolicity is equivalent to \emph{uniform expansivity}.  More precisely, let $T\in L(X)$ be invertible. We recall that $T$ is \emph{uniformly expansive} if there exists $N\in \mathbb N$ such that for every $v\in X$,
\[
\|v\| \le \frac 1 2  \max\{\|T^Nv\|, \|T^{-N}v\|\}.
\]
Then
\[
\text{$T$ is uniformly expansive $\iff$ $T$ is quasi-hyperbolic.}
\]
\end{remark}

The concept of quasi-hyperbolicity admits a complete spectral characterization. Let 
\[
\mathbb T=\{\lambda \in \mathbb C: \ |\lambda|=1\}.
\]
\begin{theorem}\label{QH}
{\rm \cite[Theorem~2.2]{BT}}\,
Let $T\in L(X)$. The following properties are equivalent:
\begin{enumerate}
\item[(a)] $T$ is quasi-hyperbolic;
\item[(b)] $\sigma_a(T)\cap \mathbb T=\emptyset$.
\end{enumerate}
\end{theorem}

\begin{remark}
In the case when $T\in L(X)$ is invertible, the statement of Theorem~\ref{QH} was established in earlier works~\cite{Eis, Hed}.
\end{remark}

\section{Setup}
\subsection{Perron property}
Let $X=(X, \|\cdot \|)$ be an arbitrary Banach space and take $(T_n)_{n\in \mathbb Z}\subset L(X)$. We consider the associated difference equation
\begin{equation}\label{lde}
x_{n+1}=T_n x_n, \quad n\in \mathbb Z,
\end{equation}
and the associated cocycle given by 
\[
T(m, n)=\begin{cases}
T_{m-1}\cdots T_n & m>n; \\
I & m=n, 
\end{cases}
\]
where $I$ is the identity operator on $X$. We will assume that 
\begin{equation}\label{bg}
\sup_{n\in \mathbb Z}\|T_n\|<\infty.
\end{equation}

\begin{definition}\label{PT}
We say that~\eqref{lde} satisfies the \emph{Perron property} if for each sequence $(y_n)_{n\in \mathbb Z}\subset X$ satisfying $\sup_{n\in \mathbb Z}\|y_n\|<\infty$, there exists a sequence $(x_n)_{n\in \mathbb Z}\subset X$ satisfying 
\[
x_{n}-T_{n-1} x_{n-1}=y_{n} \quad \text{for $n\in \mathbb Z$,}
\]
and $\sup_{n\in \mathbb Z}\|x_n\|<\infty$.
\end{definition}
The Perron property admits a very simple spectral characterization.
Let 
\[
\ell_\infty(X):=\left \{ x=(x_n)_{n\in \mathbb Z}\subset X: \ \|x\|_\infty:=\sup_{n\in \mathbb Z}\|x_n\|<\infty\right \}.
\]
Then  $\ell_\infty(X)$ is a Banach space.
We consider a  linear operator $\mathbb A\colon \ell_\infty(X)\to \ell_\infty(X)$ given by 
\[
(\mathbb A x)_n=T_{n-1}x_{n-1}, \quad n\in \mathbb Z, \ x=(x_n)_{n\in \mathbb Z}\in \ell_\infty(X).
\]
By~\eqref{bg}, $\mathbb A$ is bounded.

The following is a direct consequence of Definition~\ref{PT}.
\begin{proposition}\label{1737}
The following properties are equivalent:
\begin{enumerate}
\item[(a)] \eqref{lde} has the Perron property;
\item[(b)] $1\notin \sigma_s(\mathbb A)$.
\end{enumerate}
\end{proposition}


We will also consider $\mathbb A$ on a smaller space. More precisely, 
  let 
\[
c_0(X):=\left \{ x=(x_n)_{n\in \mathbb Z}\subset X: \ \lim_{n\to \pm \infty}x_n=0\right \},
\]
which is a closed subspace of $\ell_\infty(X)$. Clearly, $c_0(X)$ is invariant with respect to $\mathbb A$ and thus it makes sense to consider the restriction $\mathbb A':=\mathbb A\rvert_{c_0(X)}$.
The following result shows that the Perron property can be reformulated  by replacing bounded sequences with those that belong to $c_0(X)$.
\begin{proposition}\label{1913}
The following properties are equivalent:
\begin{enumerate}
\item[(a)] $1\notin \sigma_s(\mathbb A)$;
\item[(b)] $1\notin \sigma_s(\mathbb A')$.
\end{enumerate}
\end{proposition}

\begin{proof}
Set
\[
\mathbb D:=I-\mathbb A
\quad\text{and}\quad
\mathbb D':=I-\mathbb A'.
\]
Moreover, let
\[
M:=\sup_{n\in\mathbb Z}\|T_n\|<\infty.
\]

$(a)\implies(b)$.
Suppose that $\mathbb D$ is surjective. By the open mapping
theorem, there exists $C>0$ such that for every
$y\in\ell_\infty(X)$ there exists
$x\in\ell_\infty(X)$ satisfying
\begin{equation}\label{740}
\mathbb Dx=y
\quad\text{and}\quad
\|x\|_\infty\le C\|y\|_\infty.
\end{equation}

Fix $y=(y_n)_{n\in \mathbb Z}\in c_0(X)$ and take  $x=(x_n)_{n\in \mathbb Z}\in \ell_\infty(X)$ satisfying~\eqref{740}.
For each $N\in\mathbb N$, define
\[
\chi_N(n):=
\max\left\{0,\min\left\{1,2-\frac{|n|}{N}\right\}\right\},
\qquad n\in\mathbb Z.
\]
Observe that
\[
0\le\chi_N(n)\le 1,\qquad
|\chi_N(n)-\chi_N(n-1)|\le\frac1N,
\]
and that $\chi_N(n)=1$ whenever $|n|\le N$,
whereas $\chi_N(n)=0$ whenever $|n|\ge 2N$.

Define $z^{(N)}=(z_n^{(N)})_{n\in \mathbb Z}\in c_0(X)$ by
\[
z_n^{(N)}:=\chi_N(n)x_n,\qquad n\in\mathbb Z.
\]
Clearly,
\[
\|z^{(N)}\|_\infty\le C\|y\|_\infty.
\]
Furthermore, for every $n\in\mathbb Z$,
\begin{align*}
(\mathbb D'z^{(N)})_n
&=\chi_N(n)x_n
  -\chi_N(n-1)T_{n-1}x_{n-1}\\
&=\chi_N(n)(x_n-T_{n-1}x_{n-1})\\
&\quad+
  (\chi_N(n)-\chi_N(n-1))T_{n-1}x_{n-1}\\
&=\chi_N(n)y_n\\
&\quad+
  (\chi_N(n)-\chi_N(n-1))T_{n-1}x_{n-1}.
\end{align*}
Consequently,
\[
\|\mathbb D'z^{(N)}-y\|_\infty
\le
\sup_{|n|>N}\|y_n\|
+\frac{MC}{N}\|y\|_\infty.
\]
Since $y\in c_0(X)$, the right-hand side converges
to zero as $N\to\infty$.

In particular, for every $y\in c_0(X)$ there exists
$z\in c_0(X)$ such that
\[
\|z\|_\infty\le C\|y\|_\infty
\quad\text{and}\quad
\|y-\mathbb D'z\|_\infty\le\frac12\|y\|_\infty.
\]

Applying this observation successively, we construct
sequences $(z^{(k)})_{k\ge 0}$ and $(r^{(k)})_{k\ge 0}$
in $c_0(X)$ such that
\[
r^{(0)}=y,\qquad
r^{(k+1)}=r^{(k)}-\mathbb D'z^{(k)},
\]
and
\[
\|z^{(k)}\|_\infty\le C\|r^{(k)}\|_\infty,
\qquad
\|r^{(k+1)}\|_\infty
\le\frac12\|r^{(k)}\|_\infty.
\]
It follows that
\[
\|r^{(k)}\|_\infty\le 2^{-k}\|y\|_\infty
\quad\text{and}\quad
\|z^{(k)}\|_\infty\le C2^{-k}\|y\|_\infty,
\]
for $k\ge 0$.
Hence the series
\[
z:=\sum_{k=0}^\infty z^{(k)}
\]
converges in $c_0(X)$. By the continuity of $\mathbb D'$,
\[
\mathbb D'z
=\lim_{m\to\infty}\sum_{k=0}^m \mathbb D'z^{(k)}
=\lim_{m\to\infty}(y-r^{(m+1)})
=y.
\]
Thus, $\mathbb D'$ is surjective.

$(b)\implies (a)$
Suppose now that $\mathbb D'$ is surjective. Again, the open
mapping theorem implies that there exists $K>0$ such that for
every $v\in c_0(X)$ there exists $u\in c_0(X)$
satisfying
\[
\mathbb D'u=v
\quad\text{and}\quad
\|u\|_\infty\le K\|v\|_\infty.
\]

Fix $N\in\mathbb N$. For each $j\in\mathbb Z$,
consider the functions
\[
\theta_j(n):=
\max\left\{0,1-\frac{|n-jN|}{N}\right\},
\qquad n\in\mathbb Z.
\]
Observe that
\[
\sum_{j\in\mathbb Z}\theta_j(n)=1,
\qquad n\in\mathbb Z,
\]
and that each $\theta_j$ has finite support.
Moreover,
\[
\sum_{j\in\mathbb Z}
|\theta_j(n)-\theta_j(n-1)|
\le\frac{2}{N},
\qquad n\in\mathbb Z.
\]

Take an arbitrary $y=(y_n)_{n\in \mathbb Z}\in\ell_\infty(X)$.
For each $j\in\mathbb Z$, define $y^{(j)}=(y_n^{(j)})_{n\in \mathbb Z}$ by
\[
y_n^{(j)}:=
\begin{cases}
y_n, & |n-jN|\le N,\\
0,   & |n-jN|>N.
\end{cases}
\]
Since $y^{(j)}\in c_0(X)$, there exists
$x^{(j)}=(x_n^{(j)})_{n\in \mathbb Z}\in c_0(X)$ such that
\[
\mathbb D'x^{(j)}=y^{(j)}
\quad\text{and}\quad
\|x^{(j)}\|_\infty\le K\|y\|_\infty.
\]

Define $x=(x_n)_{n\in\mathbb Z}$ by
\[
x_n:=\sum_{j\in\mathbb Z}\theta_j(n)x_n^{(j)},
\qquad n\in\mathbb Z.
\]
Since the above sum has at most two nonzero terms
for each $n\in\mathbb Z$, it is well-defined.
Furthermore,
\[
\|x_n\|
\le\sum_{j\in\mathbb Z}
\theta_j(n)\|x_n^{(j)}\|
\le K\|y\|_\infty.
\]
Thus, $x\in\ell_\infty(X)$ and
\[
\|x\|_\infty\le K\|y\|_\infty.
\]

For each $n\in\mathbb Z$, we have
\begin{align*}
(\mathbb Dx)_n
&=\sum_{j\in\mathbb Z}
\theta_j(n)(x_n^{(j)}-T_{n-1}x_{n-1}^{(j)})\\
&\quad+
\sum_{j\in\mathbb Z}
(\theta_j(n)-\theta_j(n-1))
T_{n-1}x_{n-1}^{(j)}\\
&=\sum_{j\in\mathbb Z}\theta_j(n)y_n^{(j)}\\
&\quad+
\sum_{j\in\mathbb Z}
(\theta_j(n)-\theta_j(n-1))
T_{n-1}x_{n-1}^{(j)}\\
&=y_n+
\sum_{j\in\mathbb Z}
(\theta_j(n)-\theta_j(n-1))
T_{n-1}x_{n-1}^{(j)},
\end{align*}
where the last equality follows from the fact that
$y_n^{(j)}=y_n$ whenever $\theta_j(n)\ne 0$.

Consequently,
\begin{align*}
\|(\mathbb Dx)_n-y_n\|
&\le MK\|y\|_\infty
\sum_{j\in\mathbb Z}
|\theta_j(n)-\theta_j(n-1)|\\
&\le\frac{2MK}{N}\|y\|_\infty.
\end{align*}
Choosing $N$ sufficiently large so that
\[
\frac{2MK}{N}\le\frac12,
\]
we conclude that for every $y\in\ell_\infty(X)$
there exists $x\in\ell_\infty(X)$ satisfying
\[
\|x\|_\infty\le K\|y\|_\infty
\quad\text{and}\quad
\|y-\mathbb Dx\|_\infty\le\frac12\|y\|_\infty.
\]

Arguing exactly as in the final part of the proof
of $(a)\implies(b)$, but working with $\ell_\infty(X)$ instead of $c_0(X)$, we
conclude that $\mathbb D$ is surjective.
The proof is complete.

\end{proof}

\begin{remark}
In the particular case when $T_n=T$ and $T$ is invertible, Proposition~\ref{1913} follows from the equivalence between $(i)$ and $(iii)$ in the statement of~\cite[Theorem 2.1]{DP}, together with the sequence-space formulations in \cite[Propositions~3.1 and~3.2]{DP}. Here we provided a different and a more direct argument. 
\end{remark}

\subsection{Uniform noncriticality of the dual system}
Besides~\eqref{lde} we will consider its adjoint equation
\begin{equation}\label{lde-adj}
\phi_n=T_n^*\phi_{n+1}, \quad n\in \mathbb Z.
\end{equation}

\begin{definition}\label{UN}
We say that~\eqref{lde-adj} is \emph{uniformly noncritical} if there exists $N\in \mathbb N$ such that 
\begin{equation}\label{2058}
\|T(n, n-N)^*\phi\| \le \frac 1 2 \max \{\|T(n, n-2N)^*\phi\|, \|\phi\| \},
\end{equation}
for every $n\in \mathbb Z$ and $\phi \in X^*$. 
\end{definition}

\begin{remark}
Our terminology is motivated by the corresponding notion discussed in~\cite{D2026preprint} in the case of continuous time, i.e. for not necessarily invertible evolution families. We refer to~\cite{D, EPR, EPR2,  K, MS, Palmer} for the study of the notion of uniform noncriticality (and its generalizations) for invertible evolution families and ODE's.
\end{remark}

\begin{remark}\label{remark}
In the case when $T_n=T$ for $n\in \mathbb Z$, we have that~\eqref{lde-adj} is uniformly noncritical if and only if $T^*$ is quasi-hyperbolic. 
\end{remark}

The following auxiliary result shows that the condition from Definition~\ref{UN} can be iterated.
\begin{lemma}\label{lem21}
Suppose that~\eqref{lde-adj} is uniformly noncritical. Then there exists $N\in \mathbb N$ such that for $k\in \mathbb N$, we have that
\begin{equation}\label{2111}
\|T(n, n-kN)^*\phi\| \le \frac{1}{2^k} \max \{\|T(n, n-2kN)^*\phi\|, \|\phi\| \},
\end{equation}
for all $n\in \mathbb Z$ and $\phi \in X^*$. 

\end{lemma}

\begin{proof}
Let $N\in \mathbb N$ be such that~\eqref{2058} holds for  every $n\in \mathbb Z$ and $\phi \in X^*$.  We fix $n\in \mathbb Z$ and $\phi \in X^*$. Set
\[
a_j:=\|T(n, n-jN)^*\phi\|, \quad j\in \mathbb N_0.
\]
By~\eqref{2058},
\[
\begin{split}
a_{j+1} &=\|T(n, n-(j+1)N)^*\phi\| \\
&=\|T(n-jN, n-(j+1)N)^* T(n, n-jN)^*\phi\| \\
&\le \frac 1 2 \max \{\|T(n-jN, n-(j+2)N)^*T(n, n-jN)^*\phi\|, \|T( n, n-jN)^*\phi\|\} \\
&=\frac 1 2 \max \{\|T(n, n-(j+2)N)^*\phi\|, \|T( n, n-jN)^*\phi\|\},
\end{split}
\]
and thus
\begin{equation}\label{aj}
a_{j+1} \le \frac 1 2 \max \{a_j, a_{j+2}\}, \quad j\in \mathbb N_0.
\end{equation}

Fix $k\in \mathbb N$. Observe that~\eqref{2111} trivially holds if $a_k=0$. Thus, we suppose that $a_k>0$. Due to~\eqref{aj} we have two possibilities: either $a_{k+1}\ge 2a_k$ or $a_{k-1}\ge 2a_k$.

Firstly suppose that $a_{k+1}\ge 2 a_k$. By~\eqref{aj}, 
\[
2a_{k+1} \le \max \{a_k, a_{k+2}\}.
\]
Since $a_k \le \frac 12 a_{k+1}<2a_{k+1}$, it follows that $a_{k+2}\ge 2a_{k+1}$. Proceeding inductively, we obtain
\[
a_{k+j+1}\ge 2a_{k+j}, \quad j\in \mathbb N_0.
\]
Thus, $a_{2k}\ge 2^k a_k$ and~\eqref{2111} holds.

Suppose now that $a_{k-1}\ge 2a_k$. By~\eqref{aj},
\[
2a_{k-1}\le \max \{a_{k-2}, a_k\}.
\]
Since $a_k\le \frac 1 2 a_{k-1}<2a_{k-1}$, it follows that $a_{k-2}\ge 2a_{k-1}$. Inductively, 
\[
a_{k-j}\ge 2a_{k-j+1}, \quad 1\le j \le k.
\]
Therefore, $a_0\ge 2^k a_k$ which yields~\eqref{2111}.
\end{proof}

We aim to establish complete spectral characterization of uniform noncriticality. To this end, 
let 
\[
\ell_1(X^*)=\left \{\Phi=(\phi_n)_{n\in \mathbb Z}\subset X^*: \ \|\Phi\|_{\ell_1(X^*)}:=\sum_{n\in \mathbb Z}\|\phi_n\|<\infty \right \}.
\]
Then $(\ell_1(X^*), \| \cdot \|_{\ell_1(x^*)})$ is a Banach space. We define $\mathbb B\colon \ell_1(X^*)\to \ell_1(X^*)$ by
\[
(\mathbb B\Phi)_n:=T_n^*\phi_{n+1}, \quad n\in \mathbb Z, \ \Phi=(\phi_n)_{n\in \mathbb Z}\in \ell_1(X^*).
\]
It follows easily from~\eqref{bg} that $\mathbb B$ is a well-defined and bounded linear operator on $\ell_1(X^*)$. Moreover, note that for each $k\in \mathbb N$,
\[
(\mathbb B^k \Phi)_n=T(n+k, n)^*\phi_{n+k}, \quad n\in \mathbb Z, \ \Phi=(\phi_n)_{n\in \mathbb Z}\in \ell_1(X^*).
\]

\begin{proposition}\label{prop}
The following statements are equivalent:
\begin{enumerate}
\item \eqref{lde-adj} is uniformly noncritical;
\item $\mathbb B$ is quasi-hyperbolic.
\end{enumerate}
\end{proposition}

\begin{proof}
Suppose that~\eqref{lde-adj} is uniformly noncritical. By Lemma~\ref{lem21} there is $N\in \mathbb N$ such that
\begin{equation}\label{2129}
\|T(n, n-N)^*\phi\| \le \frac 1 4\max \{\|T(n, n-2N)^*\phi\|, \|\phi\| \},
\end{equation}
for every $n\in \mathbb Z$ and $\phi \in X^*$. 
Then
\[
\begin{split}
\|\mathbb B^N\Phi\|_{\ell_1(X^*)} =\sum_{n\in \mathbb Z}\|(\mathbb B^N \Phi)_n\|&=\sum_{n\in \mathbb Z}\|(\mathbb B^N \Phi)_{n-N}\|\\
&=\sum_{n\in \mathbb Z}\|T(n, n-N)^*\phi_n\| \\
&\le \frac 1 4 \sum_{n\in \mathbb Z} \max \{ \|T(n, n-2N)^*\phi_n\|, \|\phi_n\| \}\\
&\le \frac 1 4 \left (\sum_{n\in \mathbb Z}\|T(n, n-2N)^*\phi_n\|+\sum_{n\in \mathbb Z}\|\phi_n\| \right )\\
&= \frac 1 4 \left (\sum_{n\in \mathbb Z}\|(\mathbb B^{2N}\Phi)_{n-2N}\|+\sum_{n\in \mathbb Z}\|\phi_n\| \right )\\
&=\frac 1 4 \|\mathbb B^{2N}\Phi\|_{\ell_1(X^*)}+\frac 1 4\|\Phi\|_{\ell_1(X^*)}\\
&\le \frac 1 2 \max \{\|\mathbb B^{2N}\Phi\|_{\ell_1(X^*)}, \|\Phi\|_{\ell_1(X^*)}\},
\end{split}
\]
for each $\Phi=(\phi_n)_{n\in \mathbb Z}\in \ell_1(X^*)$. Therefore, $\mathbb B$ is quasi-hyperbolic.

Suppose now that $\mathbb B$ is quasi-hyperbolic. Then there exists $N\in \mathbb N$ such that 
\begin{equation}\label{2205}
    \|\mathbb B^N \Phi\|_{\ell_1(X^*)} \le \frac 1 2 \max \{\|\mathbb B^{2N}\Phi\|_{\ell_1(X^*)}, \|\Phi\|_{\ell_1(X^*)}\}, \quad \Phi \in \ell_1(X^*).
\end{equation}

Take $n\in \mathbb Z$ and $\phi \in X^*$. We define $\Phi =(\phi_m)_{m\in \mathbb Z}\in \ell_1(X^*)$ by 
\[
\phi_m=\begin{cases}
\phi & m=n; \\
0 & m\neq n.
\end{cases}
\]
Since\[
(\mathbb  B^N\Phi)_m=\begin{cases}
0 & m\neq n-N; \\
T(n, n-N)^*\phi & m=n-N,
\end{cases} 
\]
and \[
(\mathbb  B^{2N}\Phi)_m=\begin{cases}
0 & m\neq n-2N; \\
T(n, n-2N)^*\phi & m=n-2N,
\end{cases}
\]
we have that~\eqref{2058} follows directly from~\eqref{2205}.
\end{proof}
The following result will be of great importance for the proof of Theorem~\ref{MT}.
\begin{corollary}\label{1751}
The following statements are equivalent:
\begin{enumerate}
\item[(a)]  \eqref{lde-adj} is uniformly noncritical;
\item[(b)] $1\notin \sigma_a(\mathbb B)$.
\end{enumerate}

\end{corollary}

\begin{proof}
$(a)\implies (b)$ This implication follows directly from Theorem~\ref{QH} and Proposition~\ref{prop}.

$(b)\implies (a)$ In  view of Theorem~\ref{QH} and Proposition~\ref{prop} we need to show that $\sigma_a(\mathbb B)\cap \mathbb T=\emptyset$. Take $\lambda \in \mathbb T$.
Since $1\notin \sigma_a(\mathbb B)$, we have that there exists $c>0$ such that 
\[
\|(I-\mathbb B)\Phi\|_{\ell_1(X^*)}\ge c\|\Phi\|_{\ell_1(X^*)}, \quad \forall \Phi\in \ell_1(X^*).
\]
Take an arbitrary $\Phi=(\phi_n)_{n\in \mathbb Z}\in \ell_1(X^*)$ and consider $\Phi'=(\phi_n')_{n\in \mathbb Z}\in \ell_1(X^*)$, where $\phi_n':=\bar  \lambda^n \phi_n$, $n\in \mathbb Z$. Observe that 
\[
((\lambda I-\mathbb B)\Phi)_n=\lambda^{n+1}((I-\mathbb B)\Phi')_n, \quad n\in \mathbb Z.
\]
Therefore,
\[
\|(\lambda I-\mathbb B)\Phi\|_{\ell_1(X^*)}=\|(I-\mathbb B)\Phi'\|_{\ell_1(X^*)}\ge c\|\Phi'\|_{\ell_1(X^*)}=c\|\Phi\|_{\ell_1(X^*)}.
\]
We conclude that $\lambda I-\mathbb B$ is bounded from below and thus $\lambda \notin \sigma_a(\mathbb B)$. Since $\lambda \in \mathbb T$ was arbitrary, $\sigma_a(\mathbb B)\cap \mathbb T=\emptyset$ and the proof is complete.
\end{proof}

\begin{remark}
The proof of Corollary~\ref{1751} shows that~\eqref{lde-adj} is uniformly noncritical if and only if $\sigma_a(\mathbb B)\cap \mathbb T=\emptyset$.
\end{remark}

\section{Main results}
We are now in a position to state and prove the first main result of this paper.

\begin{theorem}\label{MT}
Suppose that~\eqref{bg} holds.
The following properties are equivalent:
\begin{enumerate}
\item[(a)] \eqref{lde} has the Perron property;
\item[(b)] \eqref{lde-adj} is uniformly noncritical.
\end{enumerate}
\end{theorem}

The following auxiliary lemma is the final ingredient to the proof of Theorem~\ref{MT}.

\begin{lemma}\label{duality}
Suppose that~\eqref{bg} holds.
The following properties are equivalent:
\begin{enumerate}
\item[(a)] $1\notin \sigma_s(\mathbb A')$;
\item[(b)] $1\notin \sigma_a(\mathbb B)$.
\end{enumerate}
\end{lemma}

\begin{proof}
For $\Phi=(\phi_n)_{n\in \mathbb Z}\in \ell_1(X^*)$, we consider $F_\Phi\in (c_0(X))^*$ given by 
\[
F_\Phi (x)=\sum_{n\in \mathbb Z} \phi_n(x_n), \quad x=(x_n)_{n\in \mathbb Z}\in c_0(X).
\]
Then $\Phi\mapsto F_\Phi$ is an isometric linear isomorphism between $\ell_1(X^*)$ and $(c_0(X))^*$ (see~\cite{Kot}).

We now claim that 
\begin{equation}\label{equal}
(\mathbb A')^* (F_\Phi)=F_{\mathbb B\Phi}.
\end{equation}
To this end, we take an arbitrary $x=(x_n)_{n\in \mathbb Z}\in c_0(X)$. Then 
\[
\begin{split}
((\mathbb A')^* ( F_\Phi) )(x)=F_\Phi (\mathbb A' x)=\sum_{n\in \mathbb Z}\phi_n(T_{n-1}x_{n-1})&=\sum_{n\in \mathbb Z}\phi_{n+1}(T_n x_n)\\
&=\sum_{n\in \mathbb Z} (T_n^*\phi_{n+1})(x_n)\\
&=\sum_{n\in \mathbb Z} (\mathbb B\Phi)_n (x_n) \\
&=F_{\mathbb B\Phi}(x),
\end{split}
\]
yielding~\eqref{equal}.

We now have that  \[
\|(I-\mathbb A')^*F_{\Phi}\|_{(c_0(X))^*}=\|F_\Phi-F_{\mathbb B\Phi}\|_{(c_0(X))^*}=\|F_{(I-\mathbb B)\Phi}\|_{(c_0(X))^*}=\|(I-\mathbb B)\Phi\|_{\ell_1(X^*)},
\]
for every $\Phi\in \ell_1(X^*)$. Hence, 
$I-(\mathbb A')^*$ is bounded from below if and only if $I-\mathbb B$ is bounded from below. The conclusion of the lemma now follows from Theorem~\ref{thm:t11}.

\end{proof}

We can now establish Theorem~\ref{MT}.
\begin{proof}[Proof of Theorem~\ref{MT}]
By using Proposition~\ref{1913}, Corollary~\ref{1751}  and Lemma~\ref{duality}, we have that 
\[
\begin{split}
\text{ \eqref{lde} has the Perron property} &\iff \text{$I-\mathbb A$ is surjective}\\
&\iff \text{$I-\mathbb A'$ is surjective}\\
&\iff 1\notin \sigma_a(\mathbb B) \\
&\iff \text{\eqref{lde-adj} is uniformly noncritical.}
\end{split}
\]

\end{proof}

\subsection{Shadowing}
We recall the concept of shadowing for~\eqref{lde} (see~\cite{BD}).
\begin{definition}\label{SHAD}
We say that~\eqref{lde} has the \emph{shadowing property} if for each $\varepsilon>0$ there exists $\delta>0$ such that for any sequence $(y_n)_{n\in \mathbb Z}\subset X$ satisfying 
\begin{equation}\label{pseudo}
\sup_{n\in \mathbb Z}\|y_n-T_{n-1}y_{n-1}\|\le \delta,
\end{equation}
there is a solution $(x_n)_{n\in \mathbb Z}\subset X$ of~\eqref{lde} such that 
\[
\sup_{n\in \mathbb Z}\|x_n-y_n\| \le \varepsilon.
\]
\end{definition}

The following result shows that the shadowing property and the Perron property are equivalent.

\begin{theorem}\label{equiv}
Suppose that~\eqref{bg} holds. The following properties are equivalent:
\begin{enumerate}
\item[(a)] \eqref{lde}  has the shadowing property;
\item[(b)] \eqref{lde} has the Perron property.
\end{enumerate}
\end{theorem}

\begin{proof}
$(b)\implies(a)$. This implication involves standard arguments. We include the proof for the sake of completeness.

Suppose that~\eqref{lde} has the Perron property.
Then $I-\mathbb A$ is surjective.
Hence, by the open mapping theorem, there exists $C>0$
such that for every $r\in\ell_\infty(X)$ there exists
$z\in\ell_\infty(X)$ satisfying
\[
(I-\mathbb A)z=r
\quad\text{and}\quad
\|z\|_\infty\le C\|r\|_\infty.
\]

Fix $\varepsilon>0$ and set $\delta=\varepsilon/C$.
Let $(y_n)_{n\in\mathbb Z}\subset X$ be an arbitrary sequence satisfying~\eqref{pseudo}.
Set
\[
r_n:=y_n-T_{n-1}y_{n-1},\quad n\in\mathbb Z.
\]
Since $r=(r_n)_{n\in\mathbb Z}\in\ell_\infty(X)$,
there exists $z=(z_n)_{n\in \mathbb Z}\in\ell_\infty(X)$ such that
\[
z_n-T_{n-1}z_{n-1}=r_n,\quad n\in\mathbb Z,
\]
and
\[
\|z\|_\infty\le C\|r\|_\infty\le C\delta.
\]
Setting $x_n:=y_n-z_n$ for $n\in\mathbb Z$, we have
\begin{align*}
x_n-T_{n-1}x_{n-1}
&=y_n-T_{n-1}y_{n-1}
  -(z_n-T_{n-1}z_{n-1})\\
&=r_n-r_n\\
&=0,
\end{align*}
for every $n\in \mathbb Z$.
Therefore, $(x_n)_{n\in\mathbb Z}$ is a solution of~\eqref{lde} satisfying
\[
\sup_{n\in\mathbb Z}\|x_n-y_n\|
=\|z\|_\infty\le C\delta=\varepsilon.
\]
Consequently, \eqref{lde} has the shadowing property.

$(a)\implies (b)$
Suppose that~\eqref{lde} has the shadowing property.
Let $\delta>0$ be as in Definition~\ref{SHAD} 
 corresponding to $\varepsilon=1$.

We first take an arbitrary finitely supported sequence
$r=(r_n)_{n\in\mathbb Z}$ such that
$\|r\|_\infty\le\delta$.
Since $r$ is finitely supported, there exists
$m\in\mathbb Z$ such that $r_n=0$ for every $n\le m$.
Set $y_n=0$ for $n\le m$ and define recursively
\[
y_n=T_{n-1}y_{n-1}+r_n,\quad n>m.
\]
Clearly,
\[
y_n-T_{n-1}y_{n-1}=r_n,\quad n\in\mathbb Z.
\]
In particular, $(y_n)_{n\in\mathbb Z}$ satisfies~\eqref{pseudo}.
By the shadowing property, there exists a solution
$(x_n)_{n\in\mathbb Z}$ of~\eqref{lde} such that
\[
\sup_{n\in\mathbb Z}\|y_n-x_n\|\le1.
\]
Setting $z_n:=y_n-x_n$ for $n\in\mathbb Z$, we obtain that $z=(z_n)_{n\in \mathbb Z}\in \ell_\infty(X)$ satisfies
\[
(I-\mathbb A)z=r
\quad\text{and}\quad
\|z\|_\infty\le1.
\]
By rescaling, we conclude that for every finitely
supported sequence $r$ there exists
$z\in\ell_\infty(X)$ such that
\[
(I-\mathbb A)z=r
\quad\text{and}\quad
\|z\|_\infty\le\frac{1}{\delta}\|r\|_\infty.
\]

Combining the cutoff argument from the proof of
$(a)\implies (b)$ in Proposition~\ref{1913} with the
density of finitely supported sequences in $c_0(X)$,
we conclude that for every $r\in c_0(X)$ there exists
$w\in c_0(X)$ such that
\[
\|w\|_\infty\le\frac{1}{\delta}\|r\|_\infty
\quad\text{and}\quad
\|r-(I-\mathbb A')w\|_\infty
\le\frac12\|r\|_\infty.
\]
Applying the successive approximation argument from
the same proof, we obtain that $I-\mathbb A'$ is
surjective. By Propositions~\ref{1913} and~\ref{1737}, we conclude
that~\eqref{lde} has the Perron property.

\end{proof}

\begin{remark}
To the best of our knowledge, Theorem~\ref{equiv} is new in the
infinite-dimensional setting, even in the autonomous case
$T_n=T$ when $T$ is not necessarily invertible.
In the finite-dimensional case, without any invertibility
assumption on the operators $T_n$, Theorem~\ref{equiv} was
established in the proof of \cite[Theorem~1]{D2}.
\end{remark}

The following result follows directly from Theorems~\ref{MT}  and~\ref{equiv}.
\begin{theorem}\label{MT2}
    Suppose that~\eqref{bg} holds. The following properties are equivalent:
    \begin{enumerate}
\item[(a)] \eqref{lde} has the shadowing property;
\item[(b)] \eqref{lde-adj} is uniformly noncritical.
    \end{enumerate}
\end{theorem}

We say that $T\in L(X)$ has the shadowing property if~\eqref{lde} with $T_n=T$, $n\in \mathbb Z$ has the shadowing property.
The following is a direct consequence of Theorem~\ref{MT2} (see Remark~\ref{remark}). 
\begin{corollary}\label{corof}
Suppose that $T\in L(X)$. The following properties are equivalent:
\begin{enumerate}
\item[(a)] $T$ has the shadowing property;
\item[(b)] $T^*$ is quasi-hyperbolic;
\item[(c)] $\sigma_s(T)\cap \mathbb T=\emptyset$.
\end{enumerate}
\end{corollary}

\begin{remark}
Corollary~\ref{corof} follows from~\cite[Theorem 2.1]{DP} in the case when $T$ is an invertible operator. 
\end{remark}

In order to point out an additional consequence of our result, we recall that $T\in L(X)$ has the positive shadowing property if for each $\varepsilon>0$ there exists $\delta>0$ such that for any sequence $(y_n)_{n\in \mathbb Z^+}\subset X$ satisfying 
\[
\sup_{n\in \mathbb Z^+}\|y_{n+1}-Ty_{n}\|\le \delta,
\]
there is a sequence $(x_n)_{n\in \mathbb Z^+}$ such  that $x_{n+1}=T x_n$ for $n\in \mathbb Z^+$ and 
\[
\sup_{n\in \mathbb Z^+}\|x_n-y_n\| \le \varepsilon.
\]
\begin{corollary}\label{ss}
    Let $T\in L(X)$. The following properties are equivalent:
\begin{enumerate}
\item[(a)] $T$ has the shadowing property;
\item[(b)] $T$ has the positive shadowing property.
\end{enumerate}
\end{corollary}

\begin{proof}
It follows from Corollary~\ref{corof} and~\cite[Theorem 2.3]{DP} that both the shadowing  and the positive shadowing  of $T$ are equivalent to the quasi-hyperbolicity of $T^*$.

\end{proof}

\begin{remark}
To the best of our knowledge, Corollary~\ref{ss} is a new result. In the particular case when $T$ is invertible it was established in~\cite[Theorem 1]{BPeris}.
\end{remark}

\subsection{Characterization of exponential trichotomies}

We recall the notions of  exponential dichotomy and trichotomy (in the sense of Elaydi and Hajek~\cite{EH}).
\begin{definition}
Let $J\in \{\mathbb Z, \mathbb Z^+, \mathbb Z^-\}$. We say that~\eqref{lde} admits an exponential dichotomy on $J$ is there is a sequence of projections $(P_n)_{n\in J}\subset L(X)$ and constants $D, \lambda>0$ such that the following holds:
\begin{enumerate}
\item for $n\in J$ such that $n+1\in J$,
\[
T_nP_n=P_{n+1}T_n
\]
and $T_n\rvert_{\ker P_n}\colon \ker P_n\to \ker P_{n+1}$ is an isomorphism;
\item for $m, n\in J$ with $m\ge n$,
\[
\|T(m, n)P_n\| \le De^{-\lambda (m-n)};
\]
\item for $m, n\in J$ with $m\le n$,
\[
\|T(m, n)(I-P_n)\|\le De^{-\lambda (n-m)},
\]
where 
\[
T(m, n):=\left(T(n, m)\rvert_{\ker P_m}\right )^{-1}.
\]
\end{enumerate}

\end{definition}

\begin{definition}
We say that~\eqref{lde} admits an \emph{exponential trichotomy} if the following holds:
\begin{enumerate}
\item \eqref{lde} admits an exponential dichotomy on $\mathbb Z^+$ with respect to projections $P_n^+$, $n\ge 0$;
\item \eqref{lde} admits an exponential dichotomy on $\mathbb Z^-$ with respect to projections $P_n^-$, $n\le 0$;
\item $P_0^-=P_0^- P_0^+=P_0^+P_0^-$.
\end{enumerate}
\end{definition}

We recall that a subspace $V\subset X$ is said to be \emph{complemented} if there is a closed subspace $Z\subset X$ such that $V\oplus Z=X$. We have the following characterization of exponential trichotomies.

\begin{theorem}\label{MT3}
Suppose the following:
\begin{enumerate}
\item[(i)] \eqref{bg} holds;
\item[(ii)] the subspace 
\[
\left \{v\in X: \ \sup_{n\ge 0}\|T(n, 0)v\|<\infty\right \}
\]
is complemented;
\item[(iii)] the subspace of $X$ consisting of all $v\in X$ for which there is a sequence $(x_n)_{n\in \mathbb Z^-}\subset X$ such that $x_0=v$, $x_n=T_{n-1}x_{n-1}$ for $n\le 0$ and $\sup_{n\in \mathbb Z^-}\|x_n\|<\infty$ is complemented;
\item[(iv)] if $(x_n)_{n\in \mathbb Z^-}\subset X$ is such that $x_0=0$, $x_n=T_{n-1}x_{n-1}$ for $n\le 0$ and $\sup_{n\in \mathbb Z^-}\|x_n\|<\infty$, then $x_n=0$ for each $n\in \mathbb Z^-$.
\end{enumerate}
Then the following properties are equivalent:
\begin{enumerate}
    \item[(a)] \eqref{lde} admits an exponential trichotomy;
    \item[(b)] \eqref{lde-adj} is uniformly noncritical.
\end{enumerate}
\end{theorem}

\begin{proof}
It follows by the same reasoning as the proof of~\cite[Theorem 1]{D2} by relying on~\cite[Corollaries 1.10 and 1.11]{Henry}.

\end{proof}

\begin{remark}
We note that the conditions $(ii)$ and $(iii)$ from the statement of Theorem~\ref{MT3} are trivially satisfied in the case when $X$ is finite-dimensional. On the other hand, condition $(iv)$ holds when $T_n$ is invertible for each $n\in \mathbb Z^-$.
 \end{remark}

 \begin{remark}
Theorem~\ref{MT3} is similar in spirit to~\cite[Theorem 2]{Palmer} and related results (see~\cite[Theorem 1]{EPR2}) but with important distinctions. Firstly, the results in~\cite{EPR2, Palmer} deal with ODE's and consider the case when $X$ is finite-dimensional.  More importantly, they do not provide the characterization of exponential trichotomies but rather of the property which requires the existence of exponential dichotomies on both half-lines and the nonexistence of nonzero bounded solutions for the equation on the entire line. In addition, such characterization is obtained via uniform noncriticality of the evolution family associated to the original equation rather than its adjoint.
 \end{remark}

\begin{remark}\label{complexification}
Although throughout the paper we work with complex Banach
spaces, all our main results remain valid for real Banach
spaces. This can be seen by passing to the complexification
of the underlying Banach space and of the operators $T_n$.
 In the spectral characterizations,
the spectra of real operators are understood as the
spectra of their complexifications.
\end{remark}

 \section*{Acknowledgements}  
This paper has been funded by the European Union – NextGenerationEU-StatDin\-MatAn-uniri-iz-25-108. It is a pleasure to thank Prof. M. Pituk for numerous conversations.

 \section*{AI Declaration}  
AI hasn't been used in the writing of this paper.

\end{document}